\documentclass[11pt,a4paper]{article}
\usepackage[margin=27mm]{geometry}
\usepackage{amsmath,amssymb,amsthm}
\usepackage[hidelinks]{hyperref}
\hypersetup{pdftitle={Stability and diagonal correction of one-sided Nystr\"om discretizations by quadrature by expansion},pdfauthor={Jiahua Xiang}}
\newtheorem{theorem}{Theorem}[section]
\newtheorem{lemma}[theorem]{Lemma}
\newtheorem{proposition}[theorem]{Proposition}

\theoremstyle{remark}
\numberwithin{equation}{section}
\allowdisplaybreaks[2]
\title{Stability and diagonal correction of one-sided Nystr\"om discretizations by quadrature by expansion}
\author{Jiahua Xiang\\[3pt]\small School of Mathematical Sciences, Shanghai Jiao Tong University, Shanghai, China\\
\small Correspondence: \href{mailto:cesare-borgia-ywx@sjtu.edu.cn}{\texttt{cesare-borgia-ywx@sjtu.edu.cn}}}
\date{}
\begin{document}
\maketitle
\begin{abstract}
We study a Nystr\"om discretization of the exterior Helmholtz combined-field equation on analytic plane curves. One-sided quadrature by expansion uses the same periodic trapezoidal grid for the density and the expansion coefficients. When the expansion radius is proportional to the mesh width and the expansion order is a fixed positive integer, the sampled double layer contributes an explicit multiplication operator to the limiting equation. We prove that invertibility of this modified equation is necessary and sufficient for a uniform spectral-norm bound on the discrete inverses. Under this bound, the reconstructed density converges in $L^2$ to the solution of the modified equation for every continuous right-hand side. For each fixed problem the set of exceptional positive radius ratios is finite, and a circle construction realizes an exceptional ratio for every prescribed wavenumber and expansion order. Subtracting a diagonal determined by the local parametrization speed, radius ratio and expansion order restores the physical equation and gives stability at every fixed positive ratio. For continuously differentiable densities the corrected method converges at first order. A signed asymptotic formula for the constant mode on a circle proves that this order is sharp. Circle and ellipse computations test the singular-value and density predictions separately.
\end{abstract}

\section{Introduction}
One-sided quadrature by expansion (QBX) approximates the exterior trace
of a layer potential by evaluating a local expansion at the point where
its disk touches the boundary. For a smooth density, truncating an
expansion with exact coefficients can give high-order accuracy. In an integral-equation solve, however, the density is itself unknown
and the coefficients of the expansion must be computed by quadrature. If the
expansion radius and the physical distance between neighboring sources decrease
at the same rate, their ratio remains visible to the sampled operator on every
grid. We ask which equation this discretization solves in the refinement limit,
when its matrix has a uniformly bounded inverse, and how to recover the
original density using the same sources and expansion centers.

Kl\"ockner et al.~\cite{qbx} introduced QBX and observed that the choice of
one-sided or averaged traces affects the spectrum of discretized boundary
integral operators. Epstein, Greengard and Kl\"ockner~\cite{epstein} established
truncation estimates for local expansions. Af Klinteberg and Tornberg
quantified quadrature errors in expansion coefficients~\cite{coeff} and used
such estimates to select local discretization parameters~\cite{adaptive}.
These analyses distinguish coefficient resolution from the smoothness that
controls the expansion tail. The distinction is particularly important for
the exterior double layer, whose trace includes a jump proportional to the
unknown density.

For a flat boundary, Lin, Wei and Kl\"ockner~\cite[Eq.~(12)]{lin}
derive the frequency response of a truncated normal Taylor expansion
of the modified Helmholtz single layer. Wind-Andersen~\cite{wind}
analyzes the corresponding Poisson response for Laplace QBX and proves
stability for a two-sided rule with an explicit jump and exactly
integrated coefficients. For fixed oversampling and radius ratios, the aliasing formula
in~\cite[Section~6]{wind} gives a nonzero limiting coefficient-quadrature
error for the one-sided rule at the Nyquist frequency on a circle.

We study the one-sided Helmholtz combined field with the density and the
coefficient quadrature on the same grid. Even the response to constant
data contains a persistent alias. Its amplitude varies with the speed of
the parametrization. On a circle with equally spaced nodes, this alias
can cancel the continuous eigenvalue on constants.

Beale and Lai~\cite{beale} use local analysis and Poisson summation to
correct nearly singular layer integrals. Wu and Martinsson~\cite{wu}
construct high-order local corrections for singular boundary kernels.
Here the correction is determined by the zero-frequency response of a
sampled finite QBX expansion. In each row we subtract the excess
zero-frequency response from the diagonal entry. Monotonicity of the
flat response ensures that the corrected tangent symbol remains positive
at every grid frequency.

Our first result identifies the effective combined-field equation and
characterizes uniform invertibility of the raw matrix
(Theorem~\ref{thm:criterion}). Its proof isolates a variable-coefficient
tangent-line matrix and shows that its remainder, reconstructed on the parameter circle,
converges in operator norm to a compact integral operator.
Theorem~\ref{thm:corrected} establishes stability of the corrected matrix.
Theorem~\ref{thm:rate} bounds the error for smooth densities, and
Section~\ref{sec:circle} identifies a nonzero first-order term on a circle.
The exceptional-set theorem in Section~\ref{sec:exceptions} concerns fixed
problem data. The inverse bounds throughout may depend on the radius ratio,
expansion order, parametrization, wavenumber and coupling constant.

\section{The continuous equation and the sampled expansion}\label{sec:scheme}
Let $x:\mathbb T=\mathbb R/(2\pi\mathbb Z)\to\mathbb R^2$ be a regular,
real-analytic embedding traversed counterclockwise. Write $v=|x'|$,
$\Gamma=x(\mathbb T)$ and $n=(x_2',-x_1')/v$ for its exterior normal.
Fix $k>0$ and $\eta>0$. With $G_k(x,y)=({\rm i}/4)H_0^{(1)}(k|x-y|)$, set
\[
 K(t,s)=v(s)(\partial_{n(s)}+{\rm i}\eta)G_k(x(t),x(s)),\qquad
 (\mathcal Ku)(t)=\int_{\mathbb T}K(t,s)u(s)\,ds,\qquad
 \mathcal A=\tfrac12 I+\mathcal K .
\]
The derivative acts on the source point before restriction to the curve.
The exterior trace of the double layer contributes $+\tfrac12 I$ to the
combined-field equation $\mathcal A\varphi=f$ for the exterior Dirichlet
problem~\cite{colton,kress}. We work in $H=L^2(\mathbb T,dt)$ and write
$(M_a u)(t)=a(t)u(t)$ for a bounded multiplier $a$. The speed factor in
$K$ accounts for arclength. Since $v$ is bounded above and away from zero,
pullback by $x$ is an isomorphism from $L^2(\Gamma,ds)$ onto $H$.
Thus $\mathcal A$ is invertible on $H$ by
\cite[Eq.~(2.72) and Theorem~2.27]{cw}, with coupling parameter
$-\eta$ and Sobolev index $s=-1/2$ in that reference.

Let $h=2\pi/N$, $t_i=ih$, $x_i=x(t_i)$ and $v_i=v(t_i)$ for
$0\le i<N$. Given $c>0$, put $r=ch$ and $z_i=x_i+r n(t_i)$.
The radius in units of the local tangent spacing is $r/(hv_i)=c/v_i$. For all sufficiently small $h$ the
closed disk of radius $r$ about $z_i$ touches $\Gamma$ only at $x_i$.
Write $n_j=n(t_j)$. For a nonzero vector $w$ let $\theta(w)$ denote its polar angle in a
fixed orthonormal frame. For an integer $p\ge1$, the actual kernel used
in row $i$ is
\begin{equation}\label{eq:actual}
 \begin{aligned}
 G^{[p]}_i(y)&=\frac{{\rm i}}4
 \sum_{\ell=-p}^p J_\ell(kr)H_\ell^{(1)}(k|y-z_i|)
 e^{{\rm i}\ell(\theta(y-z_i)-\theta(x_i-z_i))},
 \\
 (A_N)_{ij}&=hv_j(\partial_{n_j}+{\rm i}\eta)G^{[p]}_i(x_j).
 \end{aligned}
\end{equation}
At $j=i$ the derivative acts on the same finite sum. This gives a
well-defined self entry and already accounts for the exterior trace.
No separate jump term is added to $A_N$. The density and the coefficient
quadrature use the same $N$ points. Except in the trace estimate below,
we fix $k,\eta,c,p$ as $N\to\infty$.

Define
\begin{equation}\label{eq:definition-bias}
 W_p(u)=e^{-u}\sum_{j=0}^p\frac{u^j}{j!},\qquad
 \delta_p(a)=\sum_{m=1}^{\infty}W_p(2\pi am),\qquad
 g_c(t)=\delta_p(c/v(t)).
\end{equation}
Then $A_N^{\rm corr}=A_N-\operatorname{diag}(g_c(t_i))$.
For numerical evaluation set $\xi=e^{-2\pi a}$. Then
\[
 \delta_p(a)=\sum_{j=0}^p\frac{(2\pi a)^j}{j!}
       (\xi\partial_\xi)^j\frac{\xi}{1-\xi}.
\]
For fixed $p$, preparing this diagonal and applying it each take $O(N)$
additional work.

\subsection{A trace estimate before the fixed-ratio limit}
The following estimate relates the matrix analysis to the usual pointwise
QBX truncation and coefficient errors. Allow the radius $r$ to vary
independently of $h$ in this subsection. Suppose the density $u$ is analytic
on a fixed parameter strip and its combined potential has bounded
derivatives through degree $p+1$ up to the exterior side of the boundary.
For small enough $r$ and all $N$ with $\gamma rN\ge\log2$, the trace
error on smooth data satisfies
\begin{equation}\label{eq:prior}
 \max_i |(A_N E_Nu)_i-(\mathcal Au)(t_i)|
       \le C_1 r^{p+1}+ C_2 r^{-1}e^{-\gamma rN},
 \qquad E_Nu=(u(t_j))_j .
\end{equation}
Here $\gamma>0$ depends on the parametrization. The constants may also
depend on $p,k,\eta$ and the fixed density. To see the first term,
consider the angular trace on the circle of radius $r$ about $z_i$.
On each concentric circle of radius $\rho<r$, Graf's addition
theorem~\cite[\S10.23]{DLMF} identifies the angular Fourier projection
through degree $p$ with the finite QBX expansion with exact coefficients.
Continuity up to the exterior trace gives the same identity as $\rho\uparrow r$. The Cartesian Taylor polynomial of the exterior
potential of degree $p$ has angular frequencies at most $p$ on that
circle, and Taylor's remainder on each radial segment is $O(r^{p+1})$.
The projection has bounded sup-norm for fixed $p$.

For the coefficient error, let $\rho_0=|x(s)-z_i|\ge r$ for real $s$.
For $|y|\le\gamma r$, the squared distance at $s+{\rm i}y$, continued
using the bilinear dot product, differs from $\rho_0^2$ by at most
$2\rho_0 C|y|+C^2|y|^2\le\rho_0^2/2$ for sufficiently small fixed $\gamma$.
The continued square root has magnitude comparable to $\rho_0$ in a
fixed sector. For the complex displacement $w=x(s+{\rm i}y)-z_i$,
the factors $e^{\pm{\rm i}\theta}$ continue as
$(w_1\pm{\rm i}w_2)/\sqrt{w\cdot w}$ and are uniformly bounded.
Integer-order Bessel estimates~\cite{DLMF} give, after multiplying by the
target factors $J_\ell(kr)$, a uniform $O(1+|\log r|)$ bound for
the single layer and $O(1/r)$ for its source normal derivative.
Indeed $J_\ell(kr)=O(r^{|\ell|})$ and a spatial derivative costs at
most one inverse distance for each nonzero mode. The derivative of the
zero-mode logarithm has the same bound. The speed, normal and density
are bounded on these strips for small $r$. Shifting Fourier coefficients
to the strip edges and summing the aliases at multiples of $N$ now gives
\eqref{eq:prior}. At $r=ch$ the exponential factor is independent of $N$,
so this bound alone gives no convergence estimate for the density.

\section{The sampled double-layer kernel}\label{sec:split}

The sampled double layer has entries of order one near the diagonal.
To isolate their contribution, consider a straight line with outward
normal directed upwards. At height
$r$ the Laplace double-layer kernel at tangential displacement $s$ is
\[
 P_r(s)=\frac{r}{2\pi(s^2+r^2)} .
\]
For a harmonic function, truncating the circular expansion at degrees
$|\ell|\le p$ retains precisely the homogeneous Taylor polynomials of
degrees $0$ through $p$. Evaluation vertically downwards from the center
therefore gives the kernel
\begin{equation}\label{eq:tangent-fourier}
 L_{p,r}(s)=\sum_{j=0}^p\frac{(-r)^j}{j!}\partial_r^j P_r(s),
 \qquad
 \widehat L_{p,r}(\xi)=\tfrac12W_p(r|\xi|).
\end{equation}
Here the Fourier transform uses $e^{-{\rm i}\xi s}$ and
$\widehat P_r(\xi)=e^{-r|\xi|}/2$. The finite Taylor polynomial in
\eqref{eq:tangent-fourier} is well-defined also at $s=0$.

Write $v_i=v(t_i)$ and $a_i=c/v_i$. Scaling in \eqref{eq:tangent-fourier}
gives $hv_i L_{p,r}(hv_i m)=L_{p,a_i}(m)$. We periodize this frozen
tangent row on the nodal grid. With indices understood modulo $N$, set
\begin{equation}\label{eq:discrete-tangent}
 (B_N u)_i=\sum_{m\in\mathbb Z} b_m(a_i)u_{i+m},
 \qquad b_m(a)=L_{p,a}(m),\qquad C_N=A_N-B_N .
\end{equation}
For $a$ in the compact interval $I_c=[c/\max v,c/\min v]$ the rational
functions in \eqref{eq:tangent-fourier} give
$|b_m(a)|\le C/(1+m^2)$. Fourier inversion of the absolutely convergent
periodization of $\widehat L_{p,a}$ gives
\begin{equation}\label{eq:sampled-symbol}
 b(a,\theta)=\sum_{m\in\mathbb Z}b_m(a)e^{{\rm i}m\theta}
     =\tfrac12\sum_{q\in\mathbb Z}W_p(a|\theta+2\pi q|),\qquad
 \beta(t)=b(c/v(t),0)=\tfrac12+g_c(t).
\end{equation}
In particular, the terms $q\ne0$ contribute a positive amount to the
row sum even on constant data.

For $H=L^2(\mathbb T,dt)$, let $U_N$ assign the value $u_i$ to the
periodic half-open cell of width $h$ centered at $t_i$.
With $\|u\|_h^2=h\sum_i|u_i|^2$, $U_N$ is an isometry, and
$Q_N=U_N^*$ takes cell averages. Then $Q_NU_N=I$ and $U_NQ_N$
converges strongly to the identity on $H$. Write $E_N f=(f(t_i))_i$
for point sampling of a continuous function. The induced nodal matrix
norm is the usual spectral norm.

\begin{lemma}[The compact kernel remainder]\label{lem:compact-part}
With $d_{ij}=\operatorname{dist}_{\mathbb T}(t_i,t_j)$ and $h$ sufficiently small,
\begin{equation}\label{eq:log-envelope}
 |(C_N)_{ij}|/h\le C\bigl(1+|\log(d_{ij}+h)|\bigr).
\end{equation}
Let $K(t,s)=v(s)(\partial_{n(s)}+{\rm i}\eta)G_k(x(t),x(s))$ for $s\ne t$,
where the normal derivative acts on the source. The kernel defines a compact
operator $\mathcal K$ on $H$, and
\begin{equation}\label{eq:compact-limit}
 \|U_N C_N Q_N-\mathcal K\|_{H\to H}
 \le C\sqrt h\,(1+|\log h|).
\end{equation}
Constants may depend on the fixed $c,p,k,\eta$ and the parametrization.
\end{lemma}

\begin{proof}
Use orthogonal coordinates at $x(t_i)$ with the real axis pointing along
the tangent and the positive imaginary axis along the exterior normal.
Reflection of the frame leaves the paired angular modes unchanged. Denote by $X=-{\rm i}r$
the vector from the center to its target and by $Y$ the vector from
that center to the source $x(t_j)$. Put $d=d_{ij}$, let $\tau$ be the
signed shortest parameter displacement, and let $Y_0=v_i\tau-{\rm i}r$.
For $d$ smaller than a fixed geometric constant, Taylor's formula gives
\[
 |Y-Y_0|\le C d^2,\quad |Y|\asymp |Y_0|\asymp r+d,\quad
 |n(t_j)-{\rm i}|+|v(t_j)-v_i|\le C d .
\]
The lower bound on $|Y|$ follows from $\min v>0$ and
$|Y|\ge |Y_0|-Cd^2$. Embeddedness and compactness
give a uniform positive chord separation outside any fixed diagonal strip.

For the Laplace fundamental solution the truncated logarithmic expansion is
\[
 -\frac1{2\pi}\left(\log|Y|-\operatorname{Re}
                 \sum_{m=1}^p\frac{(X/Y)^m}{m}\right).
\]
Its source normal derivative, multiplied by the source speed, is
\[
 -\frac{v(t_j)}{2\pi}\operatorname{Re}
 \left[\frac{n(t_j)}Y\sum_{m=0}^p (X/Y)^m\right].
\]
Replacing $Y,n(t_j),v(t_j)$ by $Y_0,{\rm i},v_i$ changes this expression
by at most $C[d/(d+r)+d^2/(d+r)^2]$. Indeed, each difference of inverse
powers follows by factoring $Y^s-Y_0^s$, and $|X|=r$. The resulting
value is $v_i L_{p,r}(v_i\tau)$. All other images in the same residue
class of $B_N/h$ contribute $O(h)$ in total since
$h^{-1}\sum_{q\ne0}(1+|m+qN|^2)^{-1}=O(h)$ for $|m|\le N/2$.

To estimate the difference between the truncated Helmholtz and Laplace
kernels, put $\rho=|Y|$.
The $m=0$ term of the truncated fundamental solution is
$({\rm i}/4)J_0(kr)H_0^{(1)}(k\rho)$. Its source gradient after
subtracting $-(2\pi)^{-1}\log\rho$ is
$O(\rho(1+|\log\rho|)+r^2/\rho)$.
For $m\ge1$ the paired modes give
\[
 \frac{{\rm i}}2 J_m(kr)H_m^{(1)}(k\rho)
       \cos\big(m(\arg X-\arg Y)\big).
\]
The leading term is $(2\pi m)^{-1}\operatorname{Re}[(X/Y)^m]$.
Here $J_m(kr)=(kr/2)^m/m!+O(r^{m+2})$, and subtracting
$-{\rm i}(m-1)!(2/(k\rho))^m/\pi$ from $H_m^{(1)}(k\rho)$ leaves
$O(\rho^{2-m}(1+|\log\rho|))$ near zero. The convergent integer-order
series give the differentiated bound with one additional factor
$\rho^{-1}$ \cite{DLMF}. The same factor bounds each derivative of a
fixed angular mode. Thus the $m$th paired remainder and its source
gradient are respectively bounded by
\[
 C R_m,\quad C R_m/\rho,\qquad
 R_m=r^m\rho^{2-m}(1+|\log\rho|)+r^{m+2}\rho^{-m}.
\]
Since $r\le C\rho$, the differentiated remainder is bounded. The
single-layer term is $O(1+|\log\rho|)$ including its zeroth mode.
Together with the Laplace estimate this proves \eqref{eq:log-envelope}.

For $\sqrt h\le d\le\pi$ and $h$ sufficiently small, shifting the target
by $r$ changes the zeroth-mode boundary kernel, including its source
derivative, by at most $C h/d^2$. This follows from the bounds
$C/d$ and $C/d^2$ on the first and second spatial derivatives of $G_k$
along the shift and $J_0(kr)=1+O(r^2)$.
For $1\le m\le p$ the single- and double-layer contributions are bounded
by $C(r/d)^m(1+d^{-1})$. Moreover the tangent term divided by $h$ is
$O(h/d^2)$ by the decay of $b_m$ in its integer index.
Consequently,
\begin{equation}\label{eq:far-remainder}
 \big|(C_N)_{ij}/h-K(t_i,t_j)\big|\le Ch/d_{ij}^2
 \qquad(d_{ij}\ge\sqrt h).
\end{equation}
The kernel of $U_N C_N Q_N$ equals $(C_N)_{ij}/h$ on the $(i,j)$ cell
pair. The first parameter derivatives of $K$ are $O(d^{-2})$ off the
diagonal by the same spatial derivative bounds. Thus replacing the cell
centers by any points in their cells in $K$ costs at most another
$Ch/d^2$ on these pairs. Their row and column integrals of the absolute
difference are bounded by $Ch\int_{\sqrt h/2}^{\pi}d^{-2}\,{\rm d}d
=O(\sqrt h)$.

On the remaining band, the continuous double-layer boundary kernel is
bounded since $(x(t)-x(s))\cdot n(s)=O(|t-s|^2)$, and the single-layer
kernel has a logarithmic singularity. The row and column integrals of
$|K|$ over the band are $O(\sqrt h(1+|\log h|))$. The corresponding
discrete integrals obey the same bound by
\eqref{eq:log-envelope}, since each such row or column contains
$O(1/\sqrt h)$ cells of width $h$. Schur's estimate yields
\eqref{eq:compact-limit}. Finally $K$ is square-integrable, which gives
compactness of $\mathcal K$.
\end{proof}

\section{Uniform invertibility and the limiting density}\label{sec:stability}

The high-frequency behavior of the tangent matrix is needed in addition
to its zero-frequency value. For a continuous real function $d$ write
$D_N(d)=\operatorname{diag}(d(t_i))$ and
$s(t,\theta)=b(c/v(t),\theta)-d(t)$. Define
\[
 S_N=B_N-D_N(d),\qquad T_N=A_N-D_N(d)=S_N+C_N .
\]
We shall use $d=0$ and $d=g_c$. Write $\gamma_d(t)=s(t,0)=\beta(t)-d(t)$.

\begin{lemma}[Uniform inverse of the tangent matrix]\label{lem:parametrix}
If $\min_{t,\theta}s(t,\theta)>0$, then $S_N$ is invertible for all
sufficiently large $N$ and $\|S_N\|_2+\|S_N^{-1}\|_2$ is bounded
independently of $N$. Its lifted action and inverse satisfy
\[
 U_NS_NQ_N\longrightarrow M_{\gamma_d},\qquad
 U_NS_N^{-1}Q_N\longrightarrow M_{1/\gamma_d}
 \quad\text{strongly on }H.
\]
\end{lemma}

\begin{proof}
Let $s_m(t)$ and $e_n(t)$ be the Fourier coefficients in $\theta$ of
$s(t,\theta)$ and $1/s(t,\theta)$, using series with the sign
$e^{{\rm i}m\theta}$. The coefficients are continuous in $t$.
On each of $[-\pi,0]$ and $[0,\pi]$, the first two one-sided derivatives
of the alias sum \eqref{eq:sampled-symbol} are uniformly bounded,
since derivatives of its shifted summands decay exponentially in the
shift index. The positive lower bound gives the same derivative control
for $1/s$. The symbols are continuous and periodic. Integrating twice
by parts on the two intervals, including the possible jumps of their
first derivatives, gives
$|s_m(t)|+|e_m(t)|\le C/(1+m^2)$ uniformly in $t$.

Define $(V_Nu)_i=\sum_n e_n(t_i)u_{i+n}$. A weighted periodic shift has
norm bounded by the maximum of its weights, so $S_N$ and $V_N$ are
uniformly bounded. In the product $S_NV_N$, replacing
$e_n(t_{i+m})$ by $e_n(t_i)$ gives the identity because the
coefficient convolution at fixed $t_i$ has symbol $s(t_i,\theta)/s(t_i,\theta)=1$.
Therefore
\[
 \|S_NV_N-I\|_2\le\sum_{m,n\in\mathbb Z}
 \sup_i |s_m(t_i)|\,|e_n(t_{i+m})-e_n(t_i)|\longrightarrow0.
\]
Each term tends to zero by periodic uniform continuity and the double
sum is dominated by a summable sequence. For large $N$, $V_N(S_NV_N)^{-1}$
is a uniformly bounded right inverse, hence the inverse of $S_N$.

For continuous $f$, each fixed shift of $Q_N f$ reconstructed on the
grid cells converges uniformly to $f$ as $h\to0$. Truncating the
summable shift tail then gives $U_NS_N Q_N f\to\gamma_d f$ uniformly.
Density and the uniform operator bound give the first strong limit on
$H$. For $g=f/\gamma_d$ the first limit implies
$\|Q_N f-S_NQ_Ng\|_h\to0$. Applying $S_N^{-1}$ and reconstructing
proves the second.
\end{proof}

\begin{theorem}[Spectral stability and the effective equation]\label{thm:criterion}
Let $d$ satisfy the positivity assumption of Lemma~\ref{lem:parametrix}.
The matrices $T_N=A_N-D_N(d)$ are eventually invertible with uniformly
bounded spectral-norm inverses if and only if
\[
 \mathcal T_d=M_{\gamma_d}+\mathcal K
             =\mathcal A+M_{g_c-d}
\]
is invertible on $H$. If $\mathcal T_d$ is singular, then
$\sigma_{\min}(T_N)\to0$. In the invertible case, for $f\in C(\mathbb T)$,
\[
 U_N T_N^{-1} E_N f\longrightarrow \mathcal T_d^{-1} f\quad\text{in }H.
\]
In particular the criterion for the unmodified $A_N$ is invertibility of
$\mathcal A+M_{g_c}$.
\end{theorem}

\begin{proof}
Put $R_N=U_NS_N^{-1}Q_N$, $\mathcal K_N=U_N C_N Q_N$ and
$R=M_{1/\gamma_d}$. Since $Q_NU_N=I$, we have
$\mathcal J_N=I+R_N\mathcal K_N=I+U_NS_N^{-1}C_NQ_N$. Now
\[
 \|\mathcal J_N-R\mathcal T_d\|
 \le \|R_N\|\|\mathcal K_N-\mathcal K\|+
        \|(R_N-R)\mathcal K\|\longrightarrow0 .
\]
The first term tends to zero by Lemmas~\ref{lem:compact-part}
and~\ref{lem:parametrix}. For the second, the uniformly bounded
operators $R_N$ converge strongly to $R$, hence uniformly on the compact
closure of the image of the unit ball under $\mathcal K$.

On $\operatorname{ran} U_N$ the operator $\mathcal J_N$ represents
$S_N^{-1}T_N$ isometrically. On the orthogonal complement it is the
identity. If $\mathcal T_d$ is invertible, norm convergence gives a
uniform bound on $\|\mathcal J_N^{-1}\|$ for large $N$. Thus
$\|T_N^{-1}\|_2\le\|\mathcal J_N^{-1}\|\|S_N^{-1}\|_2$. Conversely, a singular limit
is identity plus a compact operator and has a unit null vector $w$.
Since $U_N Q_Nw\to w$, we have $\|Q_Nw\|_h\to1$ and
$\|S_N^{-1}T_NQ_Nw\|_h=\|\mathcal J_NU_NQ_Nw\|_H\to0$. The uniform bound on $S_N$ yields
the stated limit of the smallest singular value.

Combining the first strong limit of Lemma~\ref{lem:parametrix} with
\eqref{eq:compact-limit} gives $U_N T_N Q_N\to\mathcal T_d$ strongly.
If $u=\mathcal T_d^{-1}f$, then
$\|E_N f-T_NQ_Nu\|_h\to0$, since $U_N E_N f\to f$ for continuous $f$.
Applying the uniform inverse bound proves the assertion on densities.
For $d=0$, \eqref{eq:sampled-symbol} yields
$b(a,\theta)\ge W_p(\pi\max I_c)/2>0$ on $I_c\times[-\pi,\pi]$.
\end{proof}

For a nonzero continuous $f$ in the stable case, write
$\varphi=\mathcal A^{-1}f$ and $\varphi_c=(\mathcal A+M_{g_c})^{-1}f$.
The difference is given exactly by
\begin{equation}\label{eq:density-bias}
 \varphi_c-\varphi=-(\mathcal A+M_{g_c})^{-1}M_{g_c}\varphi .
\end{equation}
The bias is nonzero because $g_c$ is strictly positive. Since
$\delta_p$ decreases, a sufficient condition for stability is
\[
 q=\|\mathcal A^{-1}\|_{H\to H}\|g_c\|_\infty
   =\|\mathcal A^{-1}\|_{H\to H}\,\delta_p(c/\max v)<1 .
\]
Indeed, $\|\mathcal A^{-1}M_{g_c}\|\le q$, so the Neumann series for
$(I+\mathcal A^{-1}M_{g_c})^{-1}$ gives
$\|\varphi_c-\varphi\|_H/\|\varphi\|_H\le q/(1-q)$.
Increasing $c$ at fixed $p$ drives $q$ to zero. The inverse bounds
for the matrices hold at each fixed $c$ and need not be uniform in $c$.

\begin{theorem}[Diagonally corrected discretization]\label{thm:corrected}
For every fixed $c>0$, the matrices
$A_N^{\mathrm{corr}}=A_N-D_N(g_c)$ are eventually invertible with a
uniform spectral-norm inverse bound. Their solutions for a sampled
continuous right-hand side converge after reconstruction in $H$ to
$\mathcal A^{-1}f$.
\end{theorem}

\begin{proof}
For $a\in I_c$ put $F(s)=W_p(as)$ on $s\ge0$. This function decreases
strictly. For $0\le\theta\le\pi$, regrouping the absolutely convergent
series in \eqref{eq:sampled-symbol} gives
\begin{align*}
 2[b(a,\theta)-\delta_p(a)]
 &=\sum_{m=0}^{\infty}
    [F(2\pi m+\theta)-F(2\pi(m+1))]\\
 &\quad+\sum_{m=1}^{\infty}
    [F(2\pi m-\theta)-F(2\pi m)]\\
 &\ge W_p(\pi a)-W_p(2\pi a)>0 .
\end{align*}
Evenness covers $-\pi\le\theta\le0$. The lower bound has a positive
minimum on $I_c$. Taking $d=g_c$ in Theorem~\ref{thm:criterion} gives
$\gamma_d=1/2$ and $\mathcal T_d=\mathcal A$. Invertibility of $\mathcal A$ on
$H$ was established in Section~\ref{sec:scheme}.
\end{proof}

\section{First-order accuracy on smooth densities}\label{sec:rate}

The compact-remainder estimate controls arbitrary nodal data. A more
precise estimate on sampled smooth densities gives the convergence order
after the diagonal correction. In the following theorem the constant may
depend on the parametrization and on the fixed $p,c,k,\eta$.

\begin{theorem}\label{thm:rate}
For $p\ge1$, $u\in C^1(\mathbb T)$ and all sufficiently large $N$,
\begin{equation}\label{eq:nodal-rate}
 \|A_N^{\mathrm{corr}}E_Nu-E_N\mathcal Au\|_{\infty}
       \le C h\|u\|_{C^1}.
\end{equation}
Consequently, if $f\in C(\mathbb T)$ and $\varphi=\mathcal A^{-1}f\in C^1$, the corrected
nodal solution satisfies
\[
 \|(A_N^{\rm corr})^{-1}E_N f-E_N\varphi\|_h
       \le C h\|\varphi\|_{C^1}.
\]
Piecewise constant reconstruction gives the same order in $L^2(dt)$.
Equation~\eqref{eq:circle-order} shows that the nodal order cannot be
improved over this density class. For a stable raw system the same estimate holds
relative to its effective density $\varphi_c$ when $\varphi_c\in C^1$.
\end{theorem}

\begin{proof}
We estimate the local tangent and the remaining kernels separately. For
large $|s|$, the first term of $P_r(s)$ is $r/(2\pi s^2)$.
The terms with $j=0,1$ in \eqref{eq:tangent-fourier} cancel this term,
and its higher derivatives vanish. Expanding the rational kernel in $s^{-2}$
thus gives $|b_m(a)|\le C/(1+m^4)$ uniformly on $I_c$.
Since $\sum_m b_m(a_i)=\beta(t_i)$, the finite first absolute moment and
$|u(t_{i+m})-u(t_i)|\le h|m|\|u'\|_\infty$ yield
\[
 \|(B_N-D_N(\beta))E_Nu\|_\infty\le Ch\|u'\|_\infty.
\]
We next bound $\|C_NE_Nu-E_N\mathcal Ku\|_\infty$ by $Ch\|u\|_{C^1}$.

\emph{Laplace double layer.}
Use $X,Y,Y_0,\tau$ and $d=|\tau|$ as in Lemma~\ref{lem:compact-part}.
At a nonself node the finite geometric sum in the logarithmic
double-layer expansion has complex factor
\[
 \frac{v_j n_j}{Y-X}\big[1-(X/Y)^{p+1}\big],
\]
to which $-(2\pi)^{-1}\operatorname{Re}$ is applied. The term independent of
$X/Y$ gives the usual boundary kernel. On the tangent line its real part
is zero. For a local nonself source,
\[
 \left|\frac{v_j n_j}{Y-X}-\frac{v_i{\rm i}}{Y_0-X}\right|\le C,\qquad
 \left|(X/Y)^{p+1}-(X/Y_0)^{p+1}\right|
 \le C\left(\frac r{d+r}\right)^{p+1}\frac{d^2}{d+r}.
\]
The second inequality follows by factoring the difference of the powers
and using $Y-Y_0=O(d^2)$. The first uses $Y-X=v_i\tau+O(d^2)$.
Multiplication by $1/|Y_0-X|=1/(v_i d)$ therefore leaves a total error
bounded by $C(r/(d+r))^{p+1}$. Outside a fixed diagonal strip the
chords have a uniform positive length, and the corresponding finite
geometric remainder is $O(r^{p+1})$. The other periodized tangent
images contribute $O(h)$ per unit source parameter as in
Lemma~\ref{lem:compact-part}. At the self node the curved and
unperiodized tangent rows agree exactly for the truncated Laplace double
layer, while the boundary kernel has a bounded diagonal limit.
The sampled errors summed with weight $h$ are $O(h)$ since $r=ch$
and $\sum_{m\ge1}(1+m)^{-(p+1)}<\infty$.
The continuous Laplace double-layer boundary kernel extends smoothly
across the diagonal since its numerator vanishes to at least second
order and its denominator has a double zero there.
The ordinary trapezoidal error on this kernel times $u$ is $O(h)\|u\|_{C^1}$.

\emph{Laplace single layer.}
For all sufficiently small $h$ there is a $q_c<1$ such that $|X/Y|\le q_c$
at every nonself node. Indeed,
$|Y|^2\ge r^2+\kappa_0 d^2$ locally, with $\kappa_0>0$,
by the chord-length lower bound and the $O(d^2)$ normal component
of the chord. At nonself nodes $d\ge h$. The far part follows from separation.
The logarithmic series tail in the truncated potential is therefore
bounded by $C_c(r/(r+d))^{p+1}$. Its sampled contribution is again $O(h)$.
The singular part of the remaining boundary logarithm is
$\log|2\sin((s-t_i)/2)|$. The logarithm of the ratio of chord length to
$|2\sin((s-t_i)/2)|$ is smooth with uniform bounds. At the self node
the truncated logarithm before multiplication by $-1/(2\pi)$ equals
$\log r-\sum_{j=1}^p1/j=\log h+O(1)$.
Write $w(s)=v(s)u(s)$. The product of the singular logarithm and
$w(s)-w(t_i)$ has uniformly bounded variation, with derivative bounded
by $C\|w\|_{C^1}(1+|\log d|)$ near the target. Its trapezoidal error is
$O(h)\|w\|_{C^1}$. For the constant part use
\[
 \int_0^{2\pi}\log|2\sin(s/2)|\,ds=0,\qquad
 \sum_{m=1}^{N-1}\log(2\sin(\pi m/N))=\log N .
\]
The latter identity follows by factoring $(z^N-1)/(z-1)$ at $z=1$.
Inserting $\log h$ at the self node leaves $h\log(2\pi)$ in the
weighted sum. The bounded difference between the actual self value
and this prescription, including the smooth part, contributes $O(h)$.
This proves the same $O(h)$ estimate for the single layer.

\emph{Helmholtz remainder.}
Set $R_k(\rho)=({\rm i}/4)H_0^{(1)}(k\rho)+(2\pi)^{-1}\log\rho$.
Its first two spatial derivatives have bounds
$C\rho(1+|\log\rho|)$ and $C(1+|\log\rho|)$, respectively,
near zero. At nonself nodes, shifting the target from $x_i$ to its
center changes $R_k$ and its source normal derivative by at most
$Cr(1+|\log d|)$, since the source distance at height $s'\in[0,r]$
is comparable to $d+s'$. With $\rho=|Y|$, the zero mode after subtraction
of the Laplace term is
\[
 R_k(\rho)+(J_0(kr)-1)({\rm i}/4)H_0^{(1)}(k\rho).
\]
The second term is $O(r^2(1+|\log\rho|))$ and its source gradient is
$O(r^2/\rho)$. For each $1\le m\le p$, the difference
between the Helmholtz product and its Laplace leading term is bounded by
\[
 C\big[r^m\rho^{2-m}(1+|\log\rho|)+r^{m+2}\rho^{-m}\big].
\]
As in Lemma~\ref{lem:compact-part}, one spatial derivative costs at
most a factor $C/\rho$. Since $r\le C\rho$, the difference and its gradient
are bounded by $Cr(1+|\log\rho|)$ locally and by $Cr$ outside the strip.
At the self node the corresponding value and derivative of the regular
part stay bounded. Since $h\sum_{1\le m\le N/2}(1+|\log(mh)|)$ is
uniformly bounded and $r=ch$, the weighted sum of the absolute
differences in each row is $O(h)$.
Finally, the boundary kernels of $R_k$ and its normal derivative,
multiplied by $w$, have uniformly bounded variation by the same derivative
estimates. Their trapezoidal errors are $O(h)\|u\|_{C^1}$.
Combining the three estimates proves \eqref{eq:nodal-rate} since
$\beta-g_c=1/2$.

In the corrected case apply Theorem~\ref{thm:corrected} to the residual
in \eqref{eq:nodal-rate}, using $\|z\|_h\le\sqrt{2\pi}\|z\|_\infty$.
The piecewise constant reconstruction of $E_Nu$ differs from $u$ by
$O(h)\|u'\|_\infty$. In the raw case
$A_NE_Nu-E_N(\mathcal A+M_{g_c})u$ is exactly the same residual, and
Theorem~\ref{thm:criterion} supplies the required inverse bound.
\end{proof}

\section{Dependence on the radius ratio}\label{sec:exceptions}

Fix the boundary, its parametrization, the truncation order, the wavenumber
and the coupling constant. The exceptional ratios in
Theorem~\ref{thm:criterion} form a finite set.

\begin{theorem}\label{thm:finite}
There is a finite set $F\subset(0,\infty)$ such that the raw matrices
are uniformly invertible for all sufficiently large $N$ at each fixed
$c\in(0,\infty)\setminus F$. At each $c\in F$ their smallest singular
values tend to zero.
\end{theorem}

\begin{proof}
Write $v_{\min}=\min_t v(t)>0$, $v_{\max}=\max_t v(t)$ and
$\beta_c=\tfrac12+g_c$. On $H=L^2(\mathbb T,dt)$ the effective operator
has the factorization
\[
 \mathcal A+M_{g_c}
 =M_{\beta_c}\big(I+M_{1/\beta_c}\mathcal K\big).
\]
For $c\to\infty$, $\|g_c\|_\infty=\delta_p(c/v_{\max})\to0$,
so invertibility follows by perturbation of $\mathcal A$.
For the opposite endpoint, monotonicity of $W_p$ gives
\[
 1+\delta_p(a)\ \ge\ \frac1{2\pi a}\int_0^\infty W_p(u)\,du
 =\frac{p+1}{2\pi a}.
\]
Consequently $\min_t\beta_c(t)\to\infty$ as $c\downarrow0$, and
$\|M_{1/\beta_c}\mathcal K\|\to0$.

For complex $c$ in the open right half-plane, the series for $g_c$ is
locally uniformly convergent in $C(\mathbb T)$. On every compact subset
its $m$th term is bounded by $C(1+m^p)e^{-\varepsilon m}$ with
$\varepsilon>0$. Thus $c\mapsto\beta_c$ is holomorphic there.
The set on which $\min_t|\beta_c(t)|>0$ is open, and one of its connected
components contains the entire positive real axis.
On this component $M_{1/\beta_c}\mathcal K$ is a holomorphic compact
operator family. The analytic Fredholm theorem \cite{analyticfred} gives
isolated exceptional points since the family $I+M_{1/\beta_c}\mathcal K$
is invertible at a positive real point. Its positive real exceptional
points lie in a compact subinterval of $(0,\infty)$ by the two endpoint
estimates, hence are finite in number. Theorem~\ref{thm:criterion}
transfers this classification to the matrix sequence.
\end{proof}

\section{Circular spectra and a first-order obstruction}\label{sec:circle}

The circle permits a direct calculation from the Helmholtz coefficients.
Besides identifying an exceptional ratio, this calculation detects a
lower-order single-layer contribution that survives the diagonal correction.

\subsection{The constant-mode row sum}

Parametrize the circle by $x(t)=R(\cos t,\sin t)$, so $v=R$.
Put $z=kR$, $\nu=\eta R$, $a=c/R$, $u=kr$ and $Z=z+u$,
and write $H_n=H_n^{(1)}$. Rotational symmetry makes $A_N$ circulant. Thus the constant vector
$\mathbf 1$ satisfies $A_N\mathbf 1=\lambda_N\mathbf 1$. Applying Graf's addition
theorem to the continuous layer at radius $\rho>R$ selects the zeroth
angular mode for constant density. Taking $\rho\downarrow R$ gives
\begin{equation}
 a_0=\frac{{\rm i}\pi}{2}[zJ'_0(z)+{\rm i}\nu J_0(z)]H_0(z).
 \label{eq:circle-cont}
\end{equation}

\begin{proposition}\label{prop:circle-row}
For each fixed $p\ge1$, $k,\eta,R,c>0$,
\begin{align}
 \lambda_N &\longrightarrow a_0+\delta_p(a), \label{eq:circle-limit}\\
 N\,\operatorname{Im}\big(\lambda_N-a_0-\delta_p(a)\big)
 &\longrightarrow \nu\sum_{s=1}^{\infty}
                 \frac{W_p(2\pi as)}{s}>0. \label{eq:circle-first}
\end{align}
\end{proposition}

\begin{proof}
Apply Graf's addition theorem \cite[\S10.23]{DLMF} to the combined
field of the $N$ point sources of strengths $2\pi R/N$. In polar
coordinates $(\rho,\theta)$ about the origin, $\rho>R$, the field is
\[
 \sum_{s\in\mathbb Z}d_{sN}H_{sN}(k\rho)e^{{\rm i}sN\theta},
 \qquad d_n=\frac{{\rm i}\pi}{2}\big[zJ'_n(z)+{\rm i}\nu J_n(z)\big].
\]
Here $N^{-1}\sum_j e^{-{\rm i}njh}$ selects $n\in N\mathbb Z$, and the
source-normal derivative acts on the radial argument of $J_n$.
Translate each cylindrical wave to the center $(R+r,0)$. In local
polar coordinates $(d,\alpha)$ with $\alpha$ measured from the positive
horizontal axis, the coefficient of $J_\ell(kd)e^{{\rm i}\ell\alpha}$
is $H_{n-\ell}(Z)$. The global
series converges absolutely and uniformly on each fixed local circle
of radius $d<r$, where angular Fourier projection gives the coefficient
multiplying $J_\ell(kd)$. For the finitely many orders $|\ell|\le p$
one may choose $d$ small enough that none of these factors vanishes.
The resulting finite local expansion can then be evaluated at $(R,0)$,
whose local angle is $\pi$. Hence the exact row sum is
\begin{equation}
 \lambda_N=\sum_{s\in\mathbb Z}d_{sN}
     \sum_{\ell=-p}^p H_{sN-\ell}(Z)J_\ell(-u).
 \label{eq:circle-aliases}
\end{equation}
Integer-order reflection for the cylinder functions, followed by
$\ell\mapsto-\ell$, gives equal contributions for $s$ and $-s$.

The $s=0$ term is $a_0+O(r^{p+1})$. Summing over all $\ell$
gives $d_0H_0(z)=a_0$ by translation of the smooth zeroth global wave.
The omitted series over $|\ell|>p$ is $O(r^{p+1})$. Indeed, the
power series for $J_{|\ell|}(u)$ and the large-order estimate for
$H_{|\ell|}(Z)$ bound the summands by
$C(u/Z)^{|\ell|}/|\ell|$ uniformly for sufficiently small $r$.
Each of the finitely many remaining omitted terms is
$O(u^{|\ell|})$ by the series for $J_\ell$.

For $s\ge1$ let $n=sN>p$. Uniformly for $|\ell|\le p$ and $z\le Z\le 2z$,
the large-order formulas and the derivative recurrence give
\begin{align}
 J_n(z)Y_{n-\ell}(Z)
 &=-\frac{1}{\pi}\Big(\frac{z}{Z}\Big)^n
   \frac{\Gamma(n-\ell)}{\Gamma(n+1)}
       (Z/2)^\ell\,[1+O(n^{-1})], \label{eq:circle-product}\\
 zJ'_n(z)&=[n+O(n^{-1})]J_n(z).
 \nonumber
\end{align}
To see uniformity, put $m=n-\ell$. The power series for $J_m(w)$ gives
$(w/2)^m[1+O(m^{-1})]/m!$ uniformly for $0<w\le 2z$.
In the finite sum for $Y_m(Z)$ in \cite[Eq.~(10.8.1)]{DLMF},
the ratio of successive terms is
$Z^2/[4(j+1)(m-j-1)]\le z^2/(m-1)$ for $0\le j\le m-2$.
Relative to the leading term $-(m-1)!(2/Z)^m/\pi$, the logarithmic
and infinite-series terms are
$O((1+\log m)z^{2m}/(m!(m-1)!))$ uniformly on $[z,2z]$.
This proves the product estimate and shows that $J_m(Z)/Y_m(Z)$
decays faster than every inverse power of $m$. The derivative estimate
follows from $zJ'_n(z)=nJ_n(z)-zJ_{n+1}(z)$
\cite[\S\S10.2, 10.6]{DLMF}.

In particular, with
\[
 T_{n,N}=-\pi nJ_n(z)\sum_{\ell=-p}^p Y_{n-\ell}(Z)J_\ell(-u),
\]
the summand corresponding to $\ell=-j\le0$ tends, for fixed $s$, to
$e^{-2\pi as}(2\pi as)^j/j!$. Here
$J_{-j}(-u)=J_j(u)$, $nr/R=2\pi as$, and
$\Gamma(n+j)/\Gamma(n)\sim n^j$. For $\ell>0$ the factors
$\Gamma(n-\ell)/\Gamma(n)=O(n^{-\ell})$ and $J_\ell(-u)=O(u^\ell)$
give a zero limit. It follows that $T_{n,N}\to W_p(2\pi as)$.
For $r/R\le1$, $(z/Z)^n\le e^{-\pi as}$ and $nu/Z\le2\pi as$.
Thus the sum of the absolute values of the terms in $T_{n,N}$ is
bounded by $C(1+s^p)e^{-\pi as}$ uniformly in $s$ and large $N$.
The expression
\[
 S_{n,N}=\pi nJ_n(z)\sum_{\ell=-p}^p J_{n-\ell}(Z)J_\ell(-u)
\]
obeys the same bound multiplied by $C_M n^{-M}$ for each fixed $M$,
by the ratio estimate following \eqref{eq:circle-product}.

For sufficiently large $n$ define
$\alpha_n=zJ'_n(z)/(nJ_n(z))$. The derivative recurrence gives $\alpha_n=1+O(n^{-2})$. The contribution of the pair $\{s,-s\}$ to
\eqref{eq:circle-aliases} is exactly
\[
 (\alpha_n T_{n,N}-\nu S_{n,N}/n)
  +{\rm i}(\alpha_n S_{n,N}+\nu T_{n,N}/n).
\]
Dominated convergence gives \eqref{eq:circle-limit}. For the imaginary part, take $M=2$ in the estimate for $S_{n,N}$.
Then $N|\alpha_n S_{n,N}|\le C(1+s^p)e^{-\pi as}/(Ns^2)$, while
$N\nu T_{n,N}/n=\nu T_{n,N}/s$ has a summable majorant and tends to
$\nu W_p(2\pi as)/s$. Finally $Nr^{p+1}\to0$ for $p\ge1$, which proves
\eqref{eq:circle-first}.
\end{proof}

The corrected matrix has constant-mode eigenvalue
$\lambda_N-\delta_p(a)$. For the continuous density $1$ and right-hand
side $a_0$, the discrete corrected density on this mode is consequently
$a_0/(\lambda_N-\delta_p(a))$. Since $\mathcal A$ is invertible,
$a_0\ne0$. In particular, \eqref{eq:circle-first} implies
\begin{equation}
 \liminf_{N\to\infty}N
 \left|\frac{a_0}{\lambda_N-\delta_p(a)}-1\right|
 \ \ge\ \frac{\nu}{|a_0|}
             \sum_{s=1}^\infty\frac{W_p(2\pi as)}s>0 .
 \label{eq:circle-order}
\end{equation}
The nodal error in $\|\cdot\|_h$ is $\sqrt{2\pi}$ times the absolute
error in \eqref{eq:circle-order}. Thus the correction cannot give
$o(h)$ density error in general,
even for analytic data and arbitrarily high fixed order $p$.
This lower bound concerns $N\to\infty$ at a fixed ratio $a$.

\subsection{An exceptional radius ratio}

\begin{theorem}\label{thm:circle-failure}
For each prescribed $k>0$ and integer $p\ge1$, there is a circle of fixed
radius $R>0$ and a fixed ratio $c>0$ for which the one-sided matrices
with $\eta=k$ satisfy $\sigma_{\min}(A_N)\to0$.
\end{theorem}

\begin{proof}
Choose a root $z_*\in(0,1)$ of $J'_0(z_*)=Y_0(z_*)$.
Such a root exists since $J'_0(z)-Y_0(z)\to+\infty$ as $z\downarrow0$
and $J'_0(1)=-J_1(1)<0<Y_0(1)$ by the Bessel power series.
Take $R=z_*/k$ and $\eta=k$. Substitution in \eqref{eq:circle-cont}
gives $a_0=-d_*$, with
\[
 d_*=\frac{\pi z_*}{2}\big(J_0(z_*)^2+Y_0(z_*)^2\big)>0 .
\]
For every such $p$, $\delta_p(a)$ is continuous and strictly decreasing,
since $W'_p(t)=-e^{-t}t^p/p!$ for $t>0$. Its limits at zero and infinity
are $+\infty$ and $0$ by the endpoint estimates of
Theorem~\ref{thm:finite}. There is consequently a unique $a_*>0$ with
$\delta_p(a_*)=d_*$. Set $c=Ra_*$. Equation \eqref{eq:circle-limit} now gives
$\sigma_{\min}(A_N)\le\|A_N\mathbf1\|_2/\|\mathbf1\|_2
=|\lambda_N|\to0$. For $p=5$, numerical values for one such choice are
$z_*\simeq0.6129684437$, $d_*\simeq0.8765444625$, and
$a_*\simeq0.6912798256$.
\end{proof}

\section{Numerical verification}\label{sec:numerics}

We test two predictions of the analysis using the finite Helmholtz matrices. On a circle, a single matrix row determines every singular value. A noncircular example with nonconstant speed tests the predicted limit of the density. The calculations use double precision and uncompressed matrices, with $p=5$ except in the order comparison below.

\subsection{A vanishing singular value on the circle}
On the unit circle take $\eta=k$ and use bisection to solve $J'_0(z_*)=Y_0(z_*)$ and $\delta_p(a_*)=d_*$ from Theorem~\ref{thm:circle-failure}. To the displayed precision we obtain
\[
 k=0.612968443656753,\qquad c=0.691279825619548,\qquad a_0=-0.876544462453965.
\]
We assemble the first row by differentiating the finite Hankel--Bessel sum with respect to the source normal, including the angular derivative. We use \eqref{eq:actual} for every entry, including the self entry. A discrete Fourier transform gives the eigenvalues of the circulant matrix. Their moduli are its singular values.

On each mesh in Table~\ref{tab:circle-verification}, the modulus of the raw row sum $\lambda_N$ agrees with $\sigma_{\min}(A_N)$ to the displayed precision. For the corrected matrix the smallest singular value stays above $0.5$ on these meshes. The last column resolves the signed first-order term for the corrected row sum in \eqref{eq:circle-first}. Its predicted limit is $0.49104433$.

\begin{table}[htbp]
\centering
\caption{Unit circle at the tuned parameters. The two middle columns give the minimum eigenvalue modulus over all discrete Fourier modes.}
\label{tab:circle-verification}
\begin{tabular}{rccc}
\hline
$N$ & $\sigma_{\min}(A_N)$ & $\sigma_{\min}(A_N^{\rm corr})$
    & $N\,\mathrm{Im}(\lambda_N-\delta_p(c)-a_0)$\\
\hline
64   & $1.05154\times 10^{-2}$ & $0.510943$ & $0.491971$\\
128  & $5.22836\times 10^{-3}$ & $0.505262$ & $0.491475$\\
256  & $2.60655\times 10^{-3}$ & $0.502564$ & $0.491251$\\
512  & $1.30133\times 10^{-3}$ & $0.501261$ & $0.491145$\\
1024 & $6.50173\times 10^{-4}$ & $0.500624$ & $0.491094$\\
2048 & $3.24963\times 10^{-4}$ & $0.500310$ & $0.491069$\\
\hline
\end{tabular}
\end{table}

For comparison we change only $c$, setting it to $1$. The predicted raw constant-mode limit is $-0.460835$. At $N=64$ and $2048$ the minimum singular values are $0.448122$ and $0.460427$, respectively. Thus the loss seen in Table~\ref{tab:circle-verification} is sensitive to the radius ratio even with the same wavenumber, curve and truncation order.

At the same detuned ratio, \eqref{eq:circle-first} predicts coefficients $0.00835147$, $0.0787094$ and $0.452665$ for $p=1,3,7$, respectively. At $N=2048$ the corresponding scaled imaginary parts are $0.00252336$, $0.0789528$ and $0.452663$. The first-order asymptotic emerges slowly at $p=1$. The scaled value is still negative at $N=1024$ and reaches $0.00830577$ at $N=262144$, within $0.55\%$ of its limit. Only a single matrix row is needed for this refinement.

\subsection{Which density is recovered on an ellipse?}
Take $x(t)=(\cos t,0.65\sin t)$, $k=\eta=1.2$ and $c=1$.
Prescribe
\[
 \varphi(t)=1+0.3\cos(3t)+0.2\,{\rm i}\sin(2t),
 \qquad f=\mathcal A\varphi .
\]
The speed $v(t)$ ranges from $0.65$ to $1$, so the diagonal correction varies with the target. To compute $f$ independently of QBX, we use the logarithmic product rule described by Kress~\cite{kressquad}. We split the boundary kernel into a smooth term and a multiple of $\log(4\sin^2((t-s)/2))$. Periodic product integration integrates the logarithmic factor against the trigonometric interpolant of the smooth coefficient, using Fourier coefficients $-1/|m|$ for $m\ne0$ and zero mean. The smooth term uses the ordinary trapezoidal rule with its analytic diagonal limit. We add the exterior jump explicitly. Increasing the source count from $2N$ to $4N$ changes the sampled right-hand side by less than $5\times 10^{-15}$ in relative Euclidean norm over all test meshes. We use the $4N$-point right-hand side for both solves. As a separate check, we apply the rule to the same trigonometric density on the tuned circle. With 128 sources and 64 targets, the maximum absolute difference from the exact action of $\mathcal A$ obtained from the Fourier eigenvalues for modes $0,\pm2,\pm3$ is below $10^{-12}$.

For the effective density $\varphi_c$, the same independent rule discretizes
$(\mathcal A+M_{g_c})\varphi_c=f$ on a finer grid. The relative change from 512 to 1024 nodes is below $6\times 10^{-14}$ on their common nodes. We use the 1024-node result in Table~\ref{tab:ellipse-verification}. All QBX systems are solved directly with relative algebraic residuals below $4\times 10^{-14}$. Relative density errors are discrete Euclidean norms divided by the norm of the corresponding sampled reference density.

\begin{table}[htbp]
\centering
\caption{Relative density errors on the ellipse. Each column specifies both the matrix used for the solve and the density used for comparison.}
\label{tab:ellipse-verification}
\begin{tabular}{rccc}
\hline
$N$ & Raw vs.\ $\varphi$ & Raw vs.\ $\varphi_c$ & Corrected vs.\ $\varphi$\\
\hline
32  & $0.380284$ & $4.07256\times 10^{-2}$ & $3.83912\times 10^{-2}$\\
64  & $0.363698$ & $2.07714\times 10^{-2}$ & $1.96760\times 10^{-2}$\\
128 & $0.355776$ & $1.04919\times 10^{-2}$ & $9.95824\times 10^{-3}$\\
256 & $0.351923$ & $5.27312\times 10^{-3}$ & $5.00956\times 10^{-3}$\\
512 & $0.350025$ & $2.64345\times 10^{-3}$ & $2.51247\times 10^{-3}$\\
\hline
\end{tabular}
\end{table}

The independent effective equation predicts a relative density bias of $0.348149$ on the reference grid. At $N=512$ the raw solution differs from the physical density by $0.350025$ and from the effective density by $0.00264345$. With the diagonal correction the relative physical-density error falls from $0.0383912$ to $0.00251247$ over four doublings, with a final observed order of $0.996$, consistent with Theorem~\ref{thm:rate}.

\section{Discussion}
For fixed $c$ and nonzero continuous data, the stable raw system
converges to the solution of $(\mathcal A+M_{g_c})\varphi_c=f$.
The bias $\varphi_c-\varphi$ persists even when the discrete systems
are solved exactly. The diagonal
correction removes the bias without changing the sources or expansion
centers. The remaining first-order error is sharp even on a circle
with constant density. Eliminating the first-order term, or
obtaining bounds uniform as the ratio or the wavenumber varies with
resolution, requires estimates beyond the fixed-parameter analysis.
Schemes with oversampled coefficients or with averaged interior and exterior
traces have different sampled operators.

\section*{Statements and declarations}
\noindent\textbf{Acknowledgements.} The author conducted this research
independently as a graduate student and thanks their advisor for guidance.

\smallskip\noindent\textbf{Funding.} This research received no funding.

\smallskip\noindent\textbf{Competing interests.} The author declares no
competing interests.

\smallskip\noindent\textbf{Data and code availability.}
The ancillary files include the Python script \texttt{verify.py} and
its output \texttt{results.txt}. The script uses NumPy to compute the
entries of both tables and the reference-grid comparisons in
Section~\ref{sec:numerics}. It requires no external data.

\smallskip\noindent\textbf{Use of generative AI.}
The author used OpenAI Codex to develop and check mathematical arguments,
draft and revise the manuscript, check references, and implement the
numerical tests. The author takes full responsibility for the content.

\end{document}